\documentclass[11pt,a4paper]{article}
\usepackage[T1]{fontenc}
\usepackage[utf8]{inputenc}
\usepackage{lmodern,microtype}
\usepackage[margin=25mm]{geometry}
\usepackage{amsmath,amssymb,amsthm}
\usepackage{tikz}
\usetikzlibrary{arrows.meta}
\usepackage[hidelinks]{hyperref}

\newtheorem{theorem}{Theorem}
\newtheorem{proposition}[theorem]{Proposition}
\theoremstyle{definition}
\newtheorem{remark}[theorem]{Remark}
\newcommand{\N}{\mathbb{N}}
\newcommand{\eps}{\varepsilon}
\newenvironment{reflist}{\begin{list}{}{\setlength{\leftmargin}{1.6em}\setlength{\itemindent}{-1.6em}\setlength{\itemsep}{1pt}\setlength{\parsep}{0pt}\footnotesize}}{\end{list}}

\definecolor{cInk}{HTML}{16202A}
\definecolor{cGrey}{HTML}{6B7785}
\tikzset{
  arr/.style={-{Stealth[length=4pt,width=3.2pt]},line width=.6pt,draw=cInk},
  vertex/.style={circle,fill=cInk,inner sep=0pt,minimum size=5pt},
  lab/.style={font=\footnotesize,inner sep=2.5pt,outer sep=1.5pt},
  rail/.style={draw=cGrey!30,line width=3pt,line cap=round},
}

\newcommand{\nytt}[1]{#1}

\title{The two-queue paradox}
\author{Sjur Dyrkolbotn \and Micha\l{} Walicki}

\begin{document}

\maketitle
\begin{abstract}
\noindent
We present a non-circular paradox in the style of Yablo, in which every speaker compares two infinite queues of further speakers.
It can be presented as a countable digraph that is \emph{safe}, meaning that it has neither an odd cycle nor the Yablo graph as a finitary minor. This refutes conjectures of Walicki
and of Beringer and Schindler, and answers a question of Zeng, who independently found an uncountable counterexample.

\end{abstract}

\section{The paradox}

In Yablo's (1993) paradox, everyone in an infinite queue says that everyone behind him is lying. There is no circularity, since everyone refers only to people further back. It has been conjectured that all paradoxes without circularity share the structure of Yablo's paradox, in a sense made precise below: infinitely many sentences can be arranged in a queue so that each refers to infinitely many others further back. We present a paradox that can be formalized to yield a counterexample. Suppose that everyone stands at the head of two infinite queues that do not overlap, a main queue and a side queue, and says:
\begin{quote}
\emph{If there are at least two truth-tellers in my side queue, then the first two are no further back than the first truth-teller in my main queue, if there is one.}\nytt{\footnote{``Truth-teller'' means here simply somebody telling the truth, and should not be confused with one saying ``I am telling the truth'', who is often denoted by this name.}}
\end{quote}
Towards formalization, let the speakers be the finite strings $p$ of $0$s and $1$s, with $p0,p00,p000,\dots$ in the main queue of $p$ and
$p1,p10,p100,\dots$ in his side queue. Then everyone in a queue has the rest of it as his own main queue. Everyone refers only to longer strings, so there is no circularity. 

We work in classical infinitary propositional logic, with countable conjunctions and disjunctions. Quantifiers over numbers and a truth predicate can be used to the same effect (see Remark~\ref{rem:arith}). With each finite string $q$, we associate an atomic sentence $T(q)$, which can be read as saying that $q$ tells the truth. Everyone speaks about 'the first' (two) truth-tellers in their two queues, which we can formalize in several ways, most simply with an infinitary conjunction. As usual, we expect that each speaker $p$ tells the truth if and only if what he says is true. With $0^d$ for a string of $d$ zeros, this then requires, for all finite strings $p$:
\begin{equation}\label{eq:two}
T(p)\leftrightarrow\Bigl(\,\bigvee_{d\ge1}W_{p,d}\to\bigwedge_{d\ge1}\bigl(T(p0^d)\to W_{p,d}\bigr)\Bigr),
\quad\text{where}\quad W_{p,d}:=\bigvee_{0\le i<j<d}\bigl(T(p10^i)\wedge T(p10^j)\bigr).
\end{equation}
Here $W_{p,d}$ says that there are two truth-tellers among the first $d$ people in the side queue of $p$, who are no further back than $p0^d$, the $d$-th person behind $p$ in the main queue. If this is so when $p0^d$ is the first truth-teller there, it is so for all others. But the infinitary conjunction is about everyone in the main queue, so \eqref{eq:two} still has the structure of Yablo's paradox. Getting rid of this conjunction will give us the counterexample. First we show that (\ref{eq:two}) is indeed paradoxical.

\begin{proposition}\label{prop:paradox}
No assignment of truth values to the sentences $T(p)$, for all finite strings $p$, satisfies all instances of \eqref{eq:two}.
\end{proposition}
\begin{proof}
Suppose that one does, and call $p$ a truth-teller if $T(p)$ is true. If there were no truth-teller behind $p$ in his main queue, there would be none behind $p0$ either. Then both would be right, although $p0$ is behind $p$. So everyone has a truth-teller behind him, and every queue contains infinitely many. Now take two truth-tellers in the same queue, $q$ and $q0^d$, such that no two truth-tellers in any queue are closer to each other. There are two truth-tellers in the side queue of $q$. So, by what $q$ says about $q0^d$, there are two among the first $d$ people in it. They are fewer than $d$ places apart, a contradiction.
\end{proof}

\section{A safe paradox in graph normal form}\label{sec:G}

A theory over a set $V$ of atomic sentences is in \emph{graph normal form} (Bezem et al.\ 2012) if it consists of one equivalence $v\leftrightarrow\bigwedge_{w\in N(v)}\neg w$ for each $v\in V$, with $N(v)\subseteq V$. It can be drawn as a digraph with an arrow $v\to w$ for each $w\in N(v)$, so every arrow is a negation, and $N(v)$ is the set of \emph{out-neighbours} of $v$. A \emph{kernel} of the digraph is a set $K\subseteq V$ such that, for all $v\in V$, $v\in K$ if and only if $N(v)\cap K=\emptyset$. So the kernels are the sets of true sentences in the models of the theory, and we have a paradox if there is no kernel. The Liar becomes a vertex with a loop, and Yablo's paradox becomes the \emph{Yablo graph}, with arrows $m\to n$ for all $m<n$ in $\N$.

Are there other kinds of digraphs without a kernel? By a theorem of Richardson (1953), a digraph without odd cycles has a kernel if each vertex has only finitely many out-neighbours. In the Yablo graph, each vertex has infinitely many, and they all lie on the same infinite path. It has been conjectured that something like this is needed for a paradox without odd cycles. To state this precisely, let a \emph{ray} be a one-way infinite path $r_0\to r_1\to\cdots$, and say that a vertex $v$ \emph{dominates} it if there are infinitely many paths from $v$ to the ray that pairwise share only $v$. A digraph is \emph{safe} if it has no odd cycle and no ray containing infinitely many vertices that dominate that ray. The Yablo graph is not safe, since every vertex dominates the ray $0\to1\to2\to\cdots$. Walicki (2019, Conj.~1.2) conjectures that all safe digraphs have kernels.\footnote{His formulation is that safe digraphs are \emph{kernel-perfect}: all their induced subgraphs have kernels. But safety is hereditary: if a digraph is safe, so are all its subgraphs. So this amounts to the same.} Beringer (2025, Conj.~2.8.11) has an equivalent conjecture in terms of graph minors: every digraph without a kernel has an odd cycle or a \emph{finitary Yablo minor}. By his Theorem~4.4.2, a digraph has a finitary Yablo minor if and only if some ray contains infinitely many vertices that dominate it, so we omit a formal definition of this concept. A conjecture by Beringer and Schindler (2017) says much the same about sentences of arithmetic (see Remark~\ref{rem:arith}).

To refute these conjectures, we present \eqref{eq:two} by a safe digraph. This requires auxiliary sentences. With their help, every theory of infinitary propositional logic can be put into graph normal form. The kernels of the resulting digraph correspond to the models of the theory, if we ignore the auxiliary sentences (Bezem et al.\ 2012). So a paradox always gives us a digraph without a kernel. But which digraph we get depends on the auxiliary sentences. If we just introduce a new sentence for every subformula in \eqref{eq:two}, the result is not safe, and so not a counterexample: the sentence for $\bigwedge_{d\ge1}(T(p0^d)\to W_{p,d})$ has separate paths to everyone in the main queue of $p$, and as this is so for everyone in the queue, a ray along the queue contains infinitely many vertices that dominate it. 

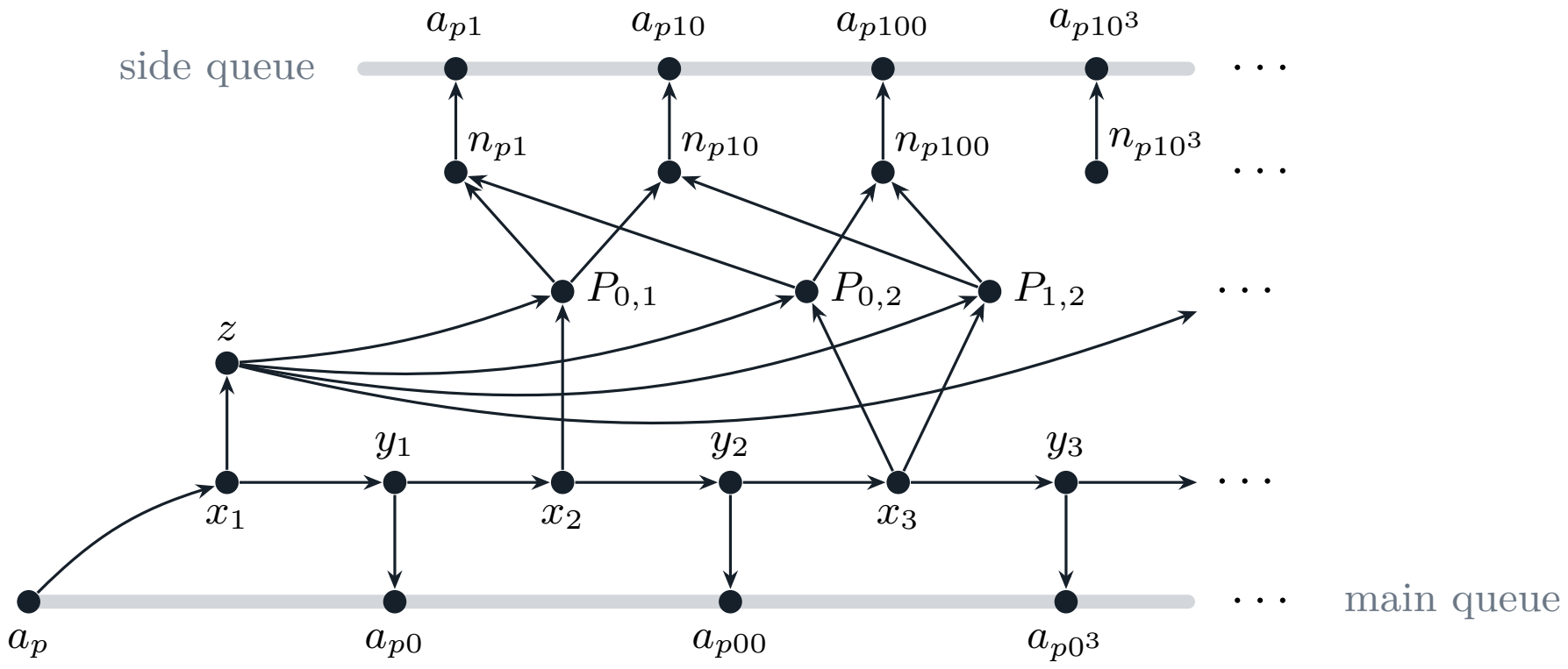
\begin{figure}[t]
\centering
\begin{tikzpicture}[x=1.15cm,y=.6cm]
\draw[rail] (0,0)--(7.6,0); \draw[rail] (2.2,6.7)--(7.6,6.7);
\node[vertex] (a) at (0,0){};
\node[vertex](a1) at (2.4,0){}; \node[vertex](a2) at (4.6,0){}; \node[vertex](a3) at (6.8,0){}; \node at (8.1,0){$\cdots$};
\node[lab,below=2pt] at (a){$a_p$};\node[lab,below=2pt] at (a1){$a_{p0}$};\node[lab,below=2pt] at (a2){$a_{p00}$};\node[lab,below=2pt] at (a3){$a_{p0^3}$};
\node[vertex](x1) at (1.3,1.5){};\node[vertex](y1) at (2.4,1.5){};\node[vertex](x2) at (3.5,1.5){};\node[vertex](y2) at (4.6,1.5){};\node[vertex](x3) at (5.7,1.5){};\node[vertex](y3) at (6.8,1.5){};\node(xx) at (8.0,1.5){$\cdots$};
\foreach \n/\l in {y1/y_1,y2/y_2,y3/y_3} \node[lab,above=1pt] at (\n){$\l$};
\node[lab,below=1pt] at (x1){$x_1$};\node[lab,below=1pt] at (x2){$x_2$};\node[lab,below=1pt] at (x3){$x_3$};
\draw[arr](a) to[bend left=14](x1);
\draw[arr](x1)--(y1);\draw[arr](y1)--(x2);\draw[arr](x2)--(y2);\draw[arr](y2)--(x3);\draw[arr](x3)--(y3);\draw[arr](y3)--(xx);
\draw[arr](y1)--(a1);\draw[arr](y2)--(a2);\draw[arr](y3)--(a3);
\node[vertex](z) at (1.3,3.0){};\node[lab,above=1pt] at (z){$z$};
\node[vertex](P01) at (3.5,3.9){};\node[vertex](P02) at (5.1,3.9){};\node[vertex](P12) at (6.3,3.9){};\node(Pd) at (8.0,3.9){$\cdots$};
\node[lab,right=1pt] at (P01){$P_{0,1}$};\node[lab,right=1pt] at (P02){$P_{0,2}$};\node[lab,right=1pt] at (P12){$P_{1,2}$};
\draw[arr](x1)--(z);\draw[arr](x2)--(P01);\draw[arr](x3)--(P02);\draw[arr](x3)--(P12);
\draw[arr](z)to[bend right=8](P01);\draw[arr](z)to[bend right=13](P02);\draw[arr](z)to[bend right=16](P12);\draw[arr](z)to[bend right=17](Pd);
\foreach \i/\x/\l in {0/2.8/1,1/4.2/10,2/5.6/100,3/7.0/10^3} {
  \node[vertex](n\i) at (\x,5.4){}; \node[vertex](s\i) at (\x,6.7){}; \draw[arr](n\i)--(s\i);
  \node[lab,above right=-1.5pt] at (n\i){$n_{p\l}$}; \node[lab,above=2pt] at (s\i){$a_{p\l}$};}
\node at (8.1,5.4){$\cdots$};\node at (8.1,6.7){$\cdots$};
\draw[arr](P01)--(n0);\draw[arr](P01)--(n1);\draw[arr](P02)--(n0);\draw[arr](P02)--(n2);\draw[arr](P12)--(n1);\draw[arr](P12)--(n2);
\node[lab,text=cGrey,anchor=west] at (8.5,0){main queue};\node[lab,text=cGrey,anchor=east] at (2.0,6.7){side queue};
\end{tikzpicture}
\caption{The part of $G$ for one speaker $p$. Every arrow is a negation. The index $p$ is omitted at $x,y,z,P$. Only $z$ has infinitely many out-neighbours.
}
\label{fig:gadget}
\end{figure}

However, to compare the first truth-tellers, $p$ need not talk about his whole main queue at once. He can pass his claim on, one person at a time. Whether or not he speaks the truth will become clear after a finite number of steps, at the latest after meeting the first two truth-tellers behind him in the side queue, for they are no further back than anyone still to come in the main queue. We call two truth-tellers in the side queue a \emph{truth pair} for $p$. If he has none, his claim is trivially true, since then the antecedent of his claim is false. An infinitary conjunction for each $p$, sitting \emph{outside} his two queues, is enough to capture this special case, and in all other cases, a truth pair is a \emph{finite} witness. Making this precise yields the digraph $G$ (Figure~\ref{fig:gadget}), defined as follows, for all strings $p$, strings $q$ containing a~$1$, $d\ge1$ and $0\le i<j$:
\[
\renewcommand{\arraystretch}{1.12}
\begin{array}{@{}r@{\;\;}r@{\;\leftrightarrow\;}l@{\;\;\;}l@{}}
\text{(i)} & a_p & \neg x_{p,1} & \text{$p$'s claim is not false}\\
\text{(ii)} & x_{p,1} & \neg y_{p,1}\wedge\neg z_p & \text{the consequent fails, and there is a truth pair for $p$}\\
\text{(iii)} & y_{p,d} & \neg a_{p0^d}\wedge\neg x_{p,d+1} & \text{$p0^d$ lies, and the consequent does not fail further back}\\
\text{(iv)} & x_{p,d+1} & \bigwedge_{i<d}\neg P_{p,i,d}\wedge\neg y_{p,d+1} & \text{still no truth pair, and the consequent fails further back}\\
\text{(v)} & z_p & \bigwedge_{i<j}\neg P_{p,i,j} & \text{there is no truth pair for $p$}\\
\text{(vi)} & P_{p,i,j} & \neg n_{p10^i}\wedge\neg n_{p10^j} & \text{$p10^i$ and $p10^j$ are a truth pair: neither of them lies}\\
\text{(vii)} & n_q & \neg a_q & \text{$q$ lies}
\end{array}
\]
Here `the consequent' is that of $p$'s claim, and `further back' means behind $p0^d$ in the main queue. Lines (iii) and (iv) are to be read on the assumption that there is a truth pair for $p$, but not among the first $d$ people in his side queue. Hence, what $p$ says is faithfully represented by $a_p$. Indeed, if the auxiliary sentences are eliminated, we get
\begin{equation}\label{eq:elim}
a_p\leftrightarrow\Bigl(\,\bigvee_{d\ge1}W_{p,d}\to\bigwedge_{d\ge1}\bigl(a_{p0^d}\to W_{p,d}\bigr)\Bigr),
\quad\text{where now}\quad W_{p,d}:=\bigvee_{0\le i<j<d}\bigl(a_{p10^i}\wedge a_{p10^j}\bigr).
\end{equation}
\nytt{This is \eqref{eq:two} with $a_q$ for $T(q)$. Using (i) to (vii), the proof of the next theorem derives  \eqref{eq:elim} showing that $G$ is paradoxical.}

\begin{theorem}\label{thm:main}
$G$ has no kernel, although it is countable, acyclic and safe.
\end{theorem}
\begin{proof}
\emph{No kernel.} By Proposition~\ref{prop:paradox}, it is enough to derive \eqref{eq:elim}. By (vi) and (vii), $W_{p,d}$ is equivalent to $\bigvee_{0\le i<j<d}P_{p,i,j}$. We get $a_p\leftrightarrow z_p\vee y_{p,1}$ from (i) and (ii), and $y_{p,d}\leftrightarrow\neg a_{p0^d}\wedge(y_{p,d+1}\vee\bigvee_{0\le i<d}P_{p,i,d})$ from (iii) and (iv). Consider any model of (i) to (vii). If $z_p$ is true, then so is $a_p$. By (v), all $W_{p,d}$ are then false, so the right-hand side of \eqref{eq:elim} is true as well.

If $z_p$ is false, then $a_p\leftrightarrow y_{p,1}$ and, by (v), some $P_{p,i,n}$ is true. This is the crucial point, because nobody after the $n$-th person in the main queue can then refute the claim: for $d>n$, $P_{p,i,n}$ is one of the disjuncts of $W_{p,d}$, so the conditional $a_{p0^d}\to W_{p,d}$ is true. As $\bigvee_{d\ge1}W_{p,d}$ is true too, the right-hand side of \eqref{eq:elim} is equivalent to $\bigwedge_{1\le d\le n}(a_{p0^d}\to W_{p,d})$. So it is enough to show that $y_{p,1}$ is equivalent to this finite conjunction too, and this takes only finitely many substitutions. For $d\ge0$, let $Y_{p,d}$ be $y_{p,d+1}\vee W_{p,d+1}$. This is what is left of the claim if the first $d$ people do not refute it. For $d\ge1$, $W_{p,d+1}$ is equivalent to $W_{p,d}\vee\bigvee_{0\le i<d}P_{p,i,d}$. So we can substitute for $y_{p,d}$ in $Y_{p,d-1}$ and distribute:
\[
Y_{p,d-1}\leftrightarrow\Bigl(\neg a_{p0^d}\wedge\Bigl(y_{p,d+1}\vee\bigvee_{0\le i<d}P_{p,i,d}\Bigr)\Bigr)\vee W_{p,d}
\leftrightarrow\bigl(a_{p0^d}\to W_{p,d}\bigr)\wedge Y_{p,d}.
\]
Applying this to $Y_{p,0}$, then to $Y_{p,1}$ in the result, and so on up to $Y_{p,n-1}$, we get
\[
y_{p,1}\leftrightarrow Y_{p,0}\leftrightarrow\bigwedge_{1\le d\le n}\bigl(a_{p0^d}\to W_{p,d}\bigr)\wedge Y_{p,n}.
\]
The first equivalence holds because $W_{p,1}$ is an empty disjunction, and so false. And $Y_{p,n}$ is true, since $P_{p,i,n}$ is one of the disjuncts of $W_{p,n+1}$. So $y_{p,1}\leftrightarrow\bigwedge_{1\le d\le n}(a_{p0^d}\to W_{p,d})$.

\emph{Acyclic.} Call the vertices with first index $p$ the \emph{cell} of $p$. Arrows inside a cell go forward in the order $n,a,x_1,y_1,x_2,\dots,z,P$, and all others lead to cells of proper extensions of $p$.

\emph{Safe.} We show that no ray $R$ contains more than one vertex that dominates it. Let $v$ dominate $R$. Then $v$ has infinitely many out-neighbours, so it is some $z_p$. In the cell of $p$ it reaches only vertices $P_{p,i,j}$, and $R$ contains at most one of them. So infinitely many of the disjoint paths from $z_p$ to $R$ leave the cell. They do so through vertices $n_{p10^m}$ with different $m$, and then stay in cells of extensions of $p10^m$. Hence $R$ meets such cells for infinitely many $m$. Along $R$, each string extends the ones before it, so all of them are initial segments of the infinite string $p1000\cdots$. For different $p$, these infinite strings are different. So only one $z_p$ can dominate $R$.
\end{proof}

So the conjectures of Walicki and Beringer are false. Dyrkolbotn and Walicki (2026) replace safety by the weaker and more discerning notion of \emph{parity-safety}.\footnote{Here domination of a ray $r_0\to r_1\to\cdots$ only counts if infinitely many of the paths are even and infinitely many are odd, where a path to $r_n$ is even if its length plus $n$ is.} It tells the Yablo graph from similar digraphs without a paradox, such as that with arrows $m\to n$ for odd $n-m$, where the even numbers are a kernel. They prove that parity-safe digraphs with countably many \emph{ends} (roughly, directions in which rays can go) contain no paradox, so it is essential that $G$ branches. As safe digraphs are parity-safe, $G$ also refutes the stronger conjecture that no parity-safe digraph contains a paradox. Zeng (2026) independently found a counterexample to Walicki's conjecture of the size of the continuum, and asks (p.~19) if there is a countable acyclic one. $G$ is such a digraph.

\begin{remark}\label{rem:arith}
The conjecture of Beringer and Schindler (2017, Conj.~4.24) is about sentences of arithmetic with a predicate $T$ for truth. A \emph{reference graph} of a sentence $\varphi$ is a digraph whose vertices are $\varphi$ and sentences reachable from $\varphi$ along the arrows, such that the truth value of each vertex depends only on which of its out-neighbours are in the extension of $T$. So each vertex is in effect a truth function of its out-neighbours, but not necessarily the conjunction of their negations, as in graph normal form. A \emph{consistent assignment} to a reference graph is a set that contains exactly those vertices that are true when it is the extension of $T$, and $\varphi$ is \emph{paradoxical} if none of its reference graphs has one. The conjecture is that a reference graph is isomorphic to one of a paradoxical sentence if and only if it contains a cycle or has a finitary Yablo minor.

$G$ refutes this conjecture too. As it is decidable whether $v\to w$, the diagonal lemma gives us a formula $\Theta(x)$ such that, for all vertices $v$ (coded by numbers), $\Theta(v)$ is true if and only if no $\Theta(w)$ with $v\to w$ is in the extension of $T$. With the arrows of $G$, these sentences form a reference graph of $\Theta(a_\eps)$, where $\eps$ is the empty string, since $a_\eps$ reaches all vertices of $G$. If $v\to w$, then $\Theta(v)$ is true when the extension of $T$ is empty, but false when it contains only $\Theta(w)$, so $\Theta(w)$ is an out-neighbour of $\Theta(v)$ in any reference graph that contains $\Theta(v)$. Hence every reference graph of $\Theta(a_\eps)$ contains all the $\Theta(v)$, and a consistent assignment to it would give a kernel of $G$.
\end{remark}

\section{The same paradox?}\label{sec:same}

Suppose that we drop the antecedent in \eqref{eq:two}, so that everyone just says:
\begin{equation}\label{eq:simple}
\parbox{.86\textwidth}{\emph{For every truth-teller behind me in my main queue, there are two truth-tellers in my side queue who are no further back than he is.}}
\end{equation}
This is still a paradox, by the proof of Proposition~\ref{prop:paradox}. But if there is no truth pair for $p$, he now makes the claim made in Yablo's paradox, that everyone behind him is lying. And this claim cannot be passed on. If everyone is lying, it would be passed on forever, and nothing would settle whether it is true. So $a_p$, or an auxiliary sentence that it leads to, must have separate paths to infinitely many people in the main queue of $p$. As this is so for everyone in the queue, some ray again contains infinitely many vertices that dominate it. So the antecedent in \eqref{eq:two} does important work: without it, no presentation by a safe digraph is possible.\footnote{This can be proved for all acyclic digraphs in which the truth values of the speakers settle those of the auxiliary sentences. But not every paradox requires vertices that dominate a ray. Zeng's uncountable digraph refutes even the weaker conjecture that every acyclic digraph without a kernel has at least one vertex that dominates a ray (see his Sect.~7.1). $G$ does not refute it, since each $z_p$ dominates a ray in the side queue of $p$.}

However, it makes no difference to who tells the truth. There are always infinitely many truth-tellers, so at least two, in the side queue of $p$. This follows from what the people in it say about the rest of it as their main queue, be it \eqref{eq:two} or \eqref{eq:simple}: otherwise, those far enough back would have no truth-teller behind them, and would all be right. So $p$ himself need not claim anything that forces truth-tellers into his side queue. The antecedent just restricts the scope of his claim, without any apparent change in content. In fact, \eqref{eq:simple} looks like a variant of Yablo's paradox that does not even need the side queue. In a single queue, everyone can say:
\begin{equation}\label{eq:single}
\parbox{.86\textwidth}{\emph{For every truth-teller behind me, there are two truth-tellers behind me who are no further back than he is.}}
\end{equation}
But for a queue indexed by natural numbers, this just means that everyone behind him is lying. For if there were truth-tellers behind him, there could not be two who are no further back than the first of them. This raises the question: are \eqref{eq:two} to \eqref{eq:single} all simply variants of Yablo's paradox?

Safety, parity-safety and finitary minors do not settle this. As \eqref{eq:two} can be presented by safe and by unsafe digraphs, these notions arguably classify presentations, not paradoxes. Moreover, a version of Yablo's paradox still trivially contains all countable paradoxes without cycles: if the queue of speakers is ordered like the rational numbers, then {\it every} countable acyclic digraph, paradoxical or not, can be obtained from Yablo's digraph by deleting vertices and arrows, since it can be linearly ordered along its arrows, and all countable linear orders embed in the rationals. Hence, while it is unclear in what sense we may find Yablo in $G$, there is a precise sense in which we can find $G$ in Yablo.

Generalizing from Russell's paradox, Priest (1994) argues that the paradoxes of self-reference are all of one kind: in each, something both must and cannot belong to a certain totality. Russell's set both must and cannot belong to itself, and the Liar both must and cannot belong to the set of all true sentences. Smith (2000) objects that such incompatible demands are alike only at some stipulated level of abstraction. Which level is the right one? Syntactic identity is too fine-grained. Logical equivalence is far too coarse-grained, since it makes every paradox a mere inconsistency, trivially equivalent to any other. After all, whenever a digraph has no kernel, some sentence both must and cannot belong to the set of all true sentences. What is missing is a theory in between, which tells us when two systems of sentences present the same paradox, and why they are not mere contradictions. The conjectures can be seen as attempts to provide such a theory, with only two kinds of semantic paradox: the Liar and Yablo's. These attempts clearly capture something important, but the two-queue paradox shows that they are not the whole story. \nytt{In fact, there is a precise sense in which these three paradoxes do capture all possible patterns of paradox. A formal statement and proof will be presented in the near future.}

\subsection*{Declaration of AI use}
GPT Astra 6.3 found a more complicated version of the counterexample while working with the authors on a proof. The two-queue paradox emerged from subsequent discussions. Claude Opus 5.6 helped with the write-up and simplified $G$.

\subsection*{References}
\begin{reflist}
\item Beringer, T. 2025. \href{https://edoc.ub.uni-muenchen.de/35655/}{\emph{Reference Patterns of Semantic Paradoxes and the Problem of Their Graph-Theoretic Characterization}}. Doctoral dissertation, LMU Munich.
\item Beringer, T. and T. Schindler. 2017. A graph-theoretic analysis of the semantic paradoxes. \href{https://doi.org/10.1017/bsl.2017.37}{\emph{Bulletin of Symbolic Logic}} 23(4): 442--92.
\item Bezem, M., C. Grabmayer and M. Walicki. 2012. Expressive power of digraph solvability. \href{https://doi.org/10.1016/j.apal.2011.08.004}{\emph{Annals of Pure and Applied Logic}} 163(3): 200--13.
\item Dyrkolbotn, S. and M. Walicki. 2026. Parity-safe digraphs with countably many ends are kernel-perfect. Preprint, \href{https://arxiv.org/abs/2611.29786}{arXiv:2611.29786}
\item Priest, G. 1994. The structure of the paradoxes of self-reference. \href{https://doi.org/10.1093/mind/103.409.25}{\emph{Mind}} 103(409): 25--34.
\item Richardson, M. 1953. Solutions of irreflexive relations. \href{https://doi.org/10.2307/1969755}{\emph{Annals of Mathematics}} 58(3): 573--90.
\item Smith, N. J. J. 2000. The principle of uniform solution (of the paradoxes of self-reference). \href{https://doi.org/10.1093/mind/109.433.117}{\emph{Mind}} 109(433): 117--22.
\item Walicki, M. 2019. Kernels of digraphs with finitely many ends. \href{https://doi.org/10.1016/j.disc.2018.10.026}{\emph{Discrete Mathematics}} 342(2): 473--86.
\item Yablo, S. 1993. Paradox without self-reference. \href{https://doi.org/10.1093/analys/53.4.251}{\emph{Analysis}} 53(4): 251--52.
\item Zeng, Q. 2026. A note on dangerous digraphs without finitary Yablo minors. Preprint, \href{https://arxiv.org/abs/2612.14981}{arXiv:2612.14981}
\end{reflist}
\end{document}